\documentclass[11pt]{article}

\usepackage{CJK,indentfirst,amscd,amsmath,amsfonts,amssymb,amsthm,cite}
\usepackage{graphicx,epstopdf,subfigure,tikz,xcolor,verbatim}
\usepackage[all]{xy}
\usepackage[perpage,symbol*]{footmisc}

\newtheorem{theorem}{Theorem}
\newtheorem{lemma}{Lemma}

\newtheorem{conjecture}{Conjecture}

\begin{document}

\pagestyle{myheadings}

\title{\bf
Proof of the girth conjecture for $D(k,q)$ in characteristic 2
\footnote{This work was supported by the Natural Science Foundation of China (No. 61977056).}
}
\author{
Chen Zhang, Lingchao Meng, Xiaoyan Cheng, Yuansheng Tang
\footnote{Corresponding author.}\\
{\it\small School of Mathematics, Yangzhou University, Jiangsu, China}\\
and Zechen Ji
\footnote{Email addresses: cz12024@163.com(C. Zhang), bcmenglc@outlook.com(L. Meng), xycheng@yzu.edu.cn(X. Cheng), ystang@yzu.edu.cn(Y. Tang), z45ji@uwaterloo.ca(Z. Ji).}\\
{\it\small Mike $\&$ Ophelia Lazaridis Quantum-Naro Centre, University of Waterloo,}\\
{\it\small Waterloo, Canada}
}
\date{}
\maketitle

\noindent\small{\bf Abstract:}
Lazebnik-Ustimenko graphs $D(k,q)$ are a well-known family of
bipartite graphs with high symmetry and large girth, widely studied in algebraic graph theory and coding theory. In 1995 F\"{u}redi et al. put forward a celebrated conjecture concerning
the exact girth of $D(k,q)$, which is still unresolved in full generality. In this paper we settle the conjecture in characteristic 2.
\vspace{1ex}


\section{Introduction}

Throughout this paper, all graphs under consideration are finite, undirected, and simple, with no loops or multiple edges. A graph $G$ is {\it edge-transitive} if for any two edges in $E(G)$, there exists an automorphism of $G$ sending the endpoints of one edge to those of the other. A {\it backtrackless walk} of length $n$ in $G$ is a vertex sequence $v_1v_2\cdots v_n$ such that consecutive vertices are adjacent and no immediate backstep is taken, that is, $v_i\sim v_{i+1}$ and $v_i\neq v_{i+2}$. A backtrackless walk $v_1v_2\cdots v_n$ is called
a {\it backtrackless circuit} if additionally $n\geq 3$ and
$v_1v_2\cdots v_nv_1v_2$ also forms a backtrackless walk. For any non-forest graph $G$, the {\it girth} $g(G)$ is defined as the length of its shortest backtrackless circuit. Consequently, every circuit achieving the girth is a simple cycle consisting of exactly $g(G)$ distinct vertices.

Graphs with large girth and high symmetry constitute fundamental research objects in extremal graph theory, finite geometry, coding theory, cryptography, network design, and quantum computation (cf. \cite{Wenger91}--\cite{ZCT26}).
Let $q$ be a prime power. For $k\geq 2$, the $q$-regular edge-transitive bipartite graph $D(k,q)$, constructed by Lazebnik and Ustimenko \cite{Lazebnik93} and extensively studied in subsequent literature (cf. \cite{Lazebnik93}--\cite{ZCT26}), admits a rigorous lower bound on its girth
(cf. \cite{LazebnikUstimenko95,Cheng14,Sun17,LazebnikSunWang17}):
\begin{align*}
g(D(k,q))\geq g_k=\left\{
\begin{array}{ll}
  k+4, & \text{if }k\text{ is even}, \\
  k+5, & \text{if }k\text{ is odd}.
\end{array}
\right.
\end{align*}

Since any backtrackless circuit in $D(k+1,q)$ naturally projects to a backtrackless circuit in $D(k,q)$,
the girth of $D(k,q)$ is increasing in $k$.
For $q\geq 4$, the exact girth of $D(k,q)$ was conjectured by F\"{u}redi et al. in \cite{Furedi95}, formally stated as follows (cf. \cite{Sun17,LazebnikSunWang17}).
   \begin{conjecture}\label{conmain}
     For every integer $k\geq 2$ and prime power $q\geq4$, the girth of $D(k,q)$ satisfies
\begin{align}
g(D(k,q))=g_k.\label{z01}
\end{align}
   \end{conjecture}

A summary of known results concerning this conjecture is presented below.
Let integers $k\geq 2$, $n\geq 2$, $r\geq 1$, $t\geq 0$ be given, let $q\geq 4$ be a power of prime $p$, and let $h$ be a divisor of $q-1$. Then, $g(D(4r+1,q))=g(D(4r+2,q))$ \cite{XCT2023}, and identity (\ref{z01}) holds whenever one of the following conditions is satisfied:
\begin{enumerate}
  \item $g_k/2=h$ \cite{Furedi95,Sun17}.
  \item $g_k/2=p^r$ \cite{Cheng14}.
  \item $g_k/2=hp^r$ \cite{Cheng16}.
  \item $k=4hp^t-5$ \cite{Sun17,XCT2023}.
  \item $k=g_np^r-5$ and $g(D(n,q))=g_n$ \cite{Sun17,CZTX26}.
  \item $k=g_np^r-4$, $g(D(n,q))=g_n$, and $n\not\equiv 3\pmod{4}$ \cite{Sun17,CZTX26}.
  \item $k=4r+3$ and $g(D(2r,q))=g_{2r}$ \cite{XCT2023}.
  \item $k=8r$ and $g(D(4r-2,q))=g_{4r-2}$ \cite{XCT2023}.
  \item $k=2(p^r+1)p^t-4$ and $p$ is odd \cite{ZCT26}.
\end{enumerate}

In addition, using computational approaches or the results established in \cite{Furedi95,Cheng14,Cheng16,Sun17,LazebnikSunWang17,XCT2023,XCT23}, several explicit girth values of $D(k, q)$ for $2 \leq k\leq 100$ and $4 \leq q\leq 97$ have been tabulated in \cite{LW26}.
Nevertheless, for any fixed characteristic $p$, Conjecture 1 remains open for infinitely many values of $k$.

In the present paper, we verify Conjecture 1 for fields of characteristic two.
Combined with the known result $g(D(k,2))=2^{\lceil\log_2 (k+4)\rceil}$ from \cite{Cheng14},
the girth of $D(k,2^m)$ is now completely determined for all integers $k\geq 2$ and $m\geq 1$.

The remainder of this paper is organized as follows. In Section \ref{sec:2}, we review the definitions of the bipartite graph $\Lambda_{k,q}$ (an isomorphic model of $D(k,q)$) and the homogeneous polynomials
$\rho_s(\alpha)$. We then recall a closed-form expression for backtrackless walks on $\Lambda_{k,q}$.
In Section \ref{sec:3}, we derive several identities for these homogeneous polynomials and recursively construct a family of sequences over $\mathbb{F}_{2^m}^*$ for $m\geq 2$.
By leveraging these identities and sequences, we finally establish the validity of Conjecture 1 in characteristic 2.

\section{Preliminaries}\label{sec:2}

Following the standard framework in \cite{Cheng14,Cheng16,XCT2023,XCT23}, we work with the isomorphic model $\Lambda_{k,q}$ instead of the original definition of $D(k,q)$ as our object of study. In this section, we first introduce the definition of $\Lambda_{k,q}$ together with a family of homogeneous polynomials over $\mathbb{F}_q$.
We then recall the closed-form expression given in \cite{XCT23} for backtrackless walks
of $\Lambda_{k,q}$.

Defined over $\mathbb{F}_q^{k+1}$, the bipartite graph \(\Lambda_{k,q}\) has vertex sets specified as follows.
The left vertex set is
\[
L_k=\{[l]=(l_0,l_1,\ldots,l_k)\in \mathbb{F}_q^{k+1}: l_1=l_2\},
\]
and the right vertex set is
\[
R_k=\{\langle r\rangle=(r_0,r_1,\ldots,r_k)\in \mathbb{F}_q^{k+1}: r_1=0\}.
\]
A vertex $[l]\in L_k$ is adjacent to a vertex $\langle r\rangle\in R_k$ in $\Lambda_{k,q}$ if and only if for all $2\le i\le k$,
   \begin{align}\label{adj_con}
      l_i+r_i=\left\{
      \begin{array}{ll}
         r_0l_{i-2}, &\text{if } i\equiv2,3(\bmod\, 4),\\
         l_0r_{i-2}, &\text{if } i\equiv0,1(\bmod\, 4).
      \end{array}\right.
   \end{align}
The isomorphism $\Lambda_{k,q}\cong D(k,q)$ is well-established in \cite{Cheng14}, which implies that $\Lambda_{k,q}$ is edge-transitive and satisfies the following girth lower bound
\begin{gather}\label{000}
g(\Lambda_{k,q})\geq g_k,\ \text{if }k\geq 2.
\end{gather}

Since $\Lambda_{k,q}$ is an edge-transitive bipartite graph, we may, without loss of generality, we restrict our attention to the backtrackless walks starting from the edge $[0]\sim\langle 0\rangle$, where $[0]$ and $\langle 0\rangle$ denote the all-zero vectors in $L_k$ and $R_k$, respectively.
For $n\geq 3$ and $\omega=(c_1,\ldots,c_{n-2})\in(\mathbb{F}_q^*)^{n-2}$, let $\gamma_k(\omega)$ denote the backtrackless walk $v_1v_2\ldots v_{n}$ in $\Lambda_{k,q}$ with $v_1=[0]$, $v_2=\langle 0\rangle$, such that the first entry of $v_j$ equals $\sum_{1\leq i<\lceil j/2\rceil}c_{j-2i}$ for each $j$ with $3\leq j\leq n$.
Importantly, the backtrackless walk $\gamma_k(\omega)=v_1v_2\ldots v_{n}$ forms a backtrackless circuit if and only if $n$ is even, write $n=2s$, and
$v_1v_2\ldots v_{2s}v_1v_2$ is the backtrackless walk given by $\gamma_k(c_1,\ldots,c_{2s-1},c_{2s})$,
where $c_{2s-1},c_{2s}\in\mathbb{F}_q^*$ satisfy
\begin{gather*}
c_1+c_3+\cdots+c_{2s-3}+c_{2s-1}=0,\\
c_2+c_4+\cdots+c_{2s-2}+c_{2s}=0.
\end{gather*}

To further analyse backtrackless walks in $\Lambda_{k,q}$,
we now introduce a family of homogeneous polynomials originally defined in \cite{Cheng14}.
Given any non-empty sequence $\alpha=(a_1,\ldots,a_n)\in(\mathbb{F}_q^*)^n$, define
	$\rho_0(\alpha)=a_1\cdots a_n$.
For every integer $s$ with $1 \leq s\leq \lfloor\frac{n}{2}\rfloor$, we define $\rho_s(\alpha)$ to be the homogeneous polynomial of degree $n-2s$ by
	$$ \rho_s(\alpha)=\sum_{1\leq i_1<\cdots<i_s\leq n-s}\frac{\prod_{j=1}^n a_j}{\prod_{j=1}^s a_{i_j+j-1} a_{i_j+j}}.$$
Each summand in this sum corresponds to the product of the remaining entries of the sequence $\alpha$ after deleting $s$ disjoint pairs $(a_i, a_{i+1})$.
We set $\rho_s(\alpha)=0$ whenever $n<2s$ or $s<0$. For the empty sequence $\eta$, we define
\begin{align*}
\rho_s(\eta)=
\left\{\begin{array}{ll}
1, &\text{if } s=0,\\
0, &\text{otherwise}.
\end{array}\right.
\end{align*}
The following lemma follows immediately from the definition of $\rho_s(\alpha)$.
\begin{lemma}\label{lemma305}
For any sequences $\alpha$, $\beta$ over $\mathbb{F}_q^*$ and $x,y\in\mathbb{F}_q^*$,
\begin{align}
\label{300}
\rho_s(\alpha,x,y,\beta)=\sum_{h}\big(\rho_h(\alpha,x)\rho_{s-h}(y,\beta)
+\rho_h(\alpha)\rho_{s-1-h}(\beta)\big).
\end{align}
In particular,
\begin{align}
\rho_s(x,y,\beta)&=\rho_{s-1}(\beta)+x\rho_s(y,\beta),\label{301}\\
\rho_s(\alpha,x,y)&=\rho_{s-1}(\alpha)+y\rho_s(\alpha,x).\label{302}
\end{align}
\end{lemma}

For any sequence $\alpha=(a_1,a_2,\ldots,a_{2n})\in(\mathbb{F}_q^*)^{2n}$ of even length, we write
\begin{gather*}
  \Delta^{\alpha}_{2t-1}= \rho_{n-t}(a_2,a_3,\ldots,a_{2n}),\\
  \nabla^{\alpha}_{2t-1}= \rho_{n-t}(a_1,a_2,\ldots,a_{2n-1}),\\
  \Delta^{\alpha}_{2t}= \rho_{n-1-t}(a_2,a_3,\ldots,a_{2n-1}),\\
  \nabla^{\alpha}_{2t}= \rho_{n-t}(a_1,a_2,\ldots,a_{2n}).
\end{gather*}
Note that $\Delta^{\alpha}_i$, $\nabla^{\alpha}_i$ are homogeneous polynomials of degree $i$ for $0\leq i\leq 2n$.
As a refinement of the closed-form expression given in \cite{Cheng14} for the backtrackless walks leading by the edge $[0]\sim\langle 0\rangle$, the following lemma was shown in \cite{XCT23}.

\begin{lemma}\label{lemma306}
For $n\geq 2$ and $\omega=(c_1,c_2,\ldots,c_{2n})\in(\mathbb{F}^*_q)^{2n}$, let
\begin{gather*}
\gamma_k(\omega)=[l^{(1)}]\langle r^{(1)}\rangle\cdots[l^{(n+1)}]\langle r^{(n+1)}\rangle.
\end{gather*}
Then, the entries of $[l^{(n+1)}]=(l_0,l_1,\ldots,l_k)$ are given by:
\begin{gather}\label{eq:rho-omega}
l_{4i}=\nabla^{\omega}_{2i+1},\ \text{if }0\leq 4i\leq k,\\
l_{4i+1}=\Delta^{\omega}_{2i+2},\ \text{if }1\leq 4i+1\leq k,\\
l_{4i+2}=y\nabla^{\omega}_{2i+1}-\nabla^{\omega}_{2i+2},\ \text{if }2\leq 4i+2\leq k,\\
l_{4i+3}=y\Delta^{\omega}_{2i+2}-\Delta^{\omega}_{2i+3},\ \text{if }3\leq 4i+3\leq k,
\end{gather}
where $y=c_2+c_4+\cdots+c_{2n}=\Delta_1^{\omega}$ is the first entry of
$\langle r^{(n+1)}\rangle$.
\end{lemma}

\section{Proof of the Main Result}\label{sec:3}

In this section, we first derive several identities for the homogenous polynomials $\rho_s(\alpha)$.
Using these identities, we then recursively construct several sequences defined over $\mathbb{F}_{2^m}^*$ with $m\geq 2$.
Combining these identities and sequences, we finally verify Conjecture 1 for the case of characteristic 2.

\subsection{Some Identities on the Homogeneous Polynomials}
In this subsection, building upon Lemma~\ref{lemma305}, we introduce a collection of further identities satisfied by the homogeneous polynomials $\rho_s(\alpha)$.

For $r\geq 2$ and $\alpha=(c_1,\ldots,c_r)\in(\mathbb{F}^*_q)^r$, define
\begin{gather*}
\tau_j(\alpha)=\rho_j(c_{1},\ldots,c_{r})+\rho_{j-1}(c_{2},\ldots,c_{r-1}),\\
\sigma_i(\alpha)=(c_{i+1\bmod r},\ldots,c_{i+r\bmod r}).
\end{gather*}
Note that $\sigma_1$ corresponds precisely the left-shift map.

\begin{lemma}\label{lemma010}
Suppose $r\geq 2$ and $\alpha\in(\mathbb{F}^*_q)^r$. Then, for any integer $j$,
$\tau_j(\sigma_i(\alpha))$
is independent of $i$.
\end{lemma}
\begin{proof}
Assume $\alpha=(c_1,\ldots,c_r)$. From (\ref{301}) and (\ref{302}) we see
\begin{align*}
\tau_j(\alpha)=&\rho_j(c_1,\ldots,c_r)+\rho_{j-1}(c_2,\ldots,c_{r-1})\\
=&(c_1\rho_j(c_2,\ldots,c_r)+\rho_{j-1}(c_3,\ldots,c_r))+\rho_{j-1}(c_2,\ldots,c_{r-1})\\
=&(c_1\rho_j(c_2,\ldots,c_r)+\rho_{j-1}(c_2,\ldots,c_{r-1}))+\rho_{j-1}(c_3,\ldots,c_r)\\
=&\rho_j(c_2,\ldots,c_r,c_1)+\rho_{j-1}(c_3,\ldots,c_r)\\
=&\tau_j(\sigma_1(\alpha)).
\end{align*}
Therefore, this lemma follows.
\end{proof}

\begin{lemma}
For $r\geq 2$, $\theta\in(\mathbb{F}^*_q)^r$ and $u,v\in\mathbb{F}^*_q$,
\begin{align}\label{r10}
\sum_h \rho_h(u,\theta,v)\rho_{j-h}(\theta)=\sum_h \rho_h(u,\theta)\rho_{j-h}(\theta,v)
\end{align}
\end{lemma}
\begin{proof}
If $r=2$, let $\theta=(a,b)\in(\mathbb{F}^*_q)^2$ and the right-hand side of (\ref{r10}) is
\begin{align*}
&uab\rho_{j}(a,b,v)
+(u+b)\rho_{j-1}(a,b,v)\\
=&\left\{
\begin{array}{ll}
uva^2b^2,&\text{if }j=0,\\
uab(a+v)+(u+b)abv,&\text{if }j=1,\\
(u+b)(a+v),&\text{if }j=2,\\
0,&\text{if }j\not\in\{0,1,2\}
\end{array}
\right.\\
=&ab\rho_j(u,a,b,v)+\rho_{j-1}(u,a,b,v)
\end{align*}
which equals to the left-hand side of (\ref{r10}). Hence, (\ref{r10}) is valid for $r=2$.

Now we assume $k\geq 2$ and that (\ref{r10}) is valid for $r=k$.
For $a\in\mathbb{F}^*_q$ and $\theta=(\omega,a)\in(\mathbb{F}^*_q)^{k+1}$, from (\ref{302}) we see
\begin{align*}
&\sum_h \rho_h(u,\omega,a,v)\rho_{j-h}(\omega,a)\\
=&\sum_h \big(\rho_{h-1}(u,\omega)+v\rho_h(u,\omega,a)\big)\rho_{j-h}(\omega,a)\\
=&\sum_h \big(\rho_{h}(u,\omega,a)\rho_{j-1-h}(\omega)+v\rho_h(u,\omega,a)\rho_{j-h}(\omega,a)\big)\\
=&\sum_h\rho_{h}(u,\omega,a)\big(\rho_{j-1-h}(\omega)+v\rho_{j-h}(\omega,a)\big)\\
=&\sum_h \rho_{h}(u,\omega,a)\rho_{j-h}(\omega,a,v).
\end{align*}
Hence, (\ref{r10}) is valid for $r=k+1$.

By induction, the proof is completed.
\end{proof}

From now on, we assume $q=2^m$ with $m\geq2$.

\begin{lemma}
Suppose $r\geq 2$ and $\theta\in(\mathbb{F}^*_{2^m})^r$.
Then, for any integer $j$ we have
\begin{align}\label{r01}
\tau_j(\theta,\theta)=
\left\{\begin{array}{ll}
\big(\tau_{j/2}(\theta))^2,&\text{if }j\text{ is even},\\
0,&\text{if }j\text{ is odd}.
\end{array}\right.
\end{align}
\end{lemma}
\begin{proof}
Suppose $\theta=(u,\omega,v)$, where $u,v\in\mathbb{F}^*_{2^m}$.
Then, from (\ref{300}) we have
\begin{align*}
&\tau_j(u,\omega,v,u,\omega,v)\nonumber\\
=&\rho_j(u,\omega,v,u,\omega,v)+\rho_{j-1}(\omega,v,u,\omega)
\nonumber\\
=&\sum_{h}\big(\rho_h(u,\omega,v)\rho_{j-h}(u,\omega,v)+\rho_h(u,\omega)\rho_{j-1-h}(\omega,v)
\nonumber\\
&\ \ \ \ \ +\rho_h(\omega,v)\rho_{j-1-h}(u,\omega)+\rho_h(\omega)\rho_{j-2-h}(\omega)\big)\nonumber\\
=&\left\{\begin{array}{ll}
(\rho_{j/2}(u,\omega,v))^2+(\rho_{j/2-1}(\omega))^2,&\text{if }j\text{ is even},\\
0,&\text{if }j\text{ is odd},
\end{array}\right.\nonumber\\
=&\left\{\begin{array}{ll}
\big(\tau_{j/2}(u,\omega,v))^2,&\text{if }j\text{ is even},\\
0,&\text{if }j\text{ is odd}.
\end{array}\right.
\end{align*}
Hence, we have (\ref{r01}).
\end{proof}

\begin{lemma}\label{lem2}
Suppose $r\geq 1$, $\theta\in(\mathbb{F}^*_{2^m})^r$ and $a,b\in\mathbb F^*_{2^m}$ with $s=a+b\neq 0$.
Then, for any integer $j$ we have
\begin{align}
&\tau_j(\theta,s,\theta,a,b)
=\sum_{h}\tau_h(\theta,s)\tau_{j-h}(\theta,a,b).
\label{203}
\end{align}
\end{lemma}
\begin{proof}
If $r=1$, we have $\theta\in \mathbb{F}^*_{2^m}$ and
\begin{align*}
\tau_j(\theta,s)=&
\left\{
\begin{array}{ll}
\theta s,&\text{if }j=0,\\
0,&\text{if }j\neq 0,
\end{array}\right.\\
\tau_j(\theta,a,b)=&
\left\{
\begin{array}{ll}
\theta ab,&\text{if }j=0,\\
\theta+b+a,&\text{if }j=1,\\
0,&\text{if }j\not\in\{0,1\},
\end{array}\right.\\
\tau_j(\theta,s,\theta,a,b)=&
\left\{
\begin{array}{ll}
\theta^2sab,&\text{if }j=0,\\
\theta s(\theta+b+a),&\text{if }j=1,\\
b+s+a,&\text{if }j=2,\\
0,&\text{if }j\not\in\{0,1,2\}.
\end{array}\right.
\end{align*}
Hence, with respect to $a+b+s=0$ we see that (\ref{203}) is valid for $r=1$.

If $r\geq 2$ and $\theta=(u,\omega,v)$ with $u,v\in\mathbb{F}^*_{2^m}$, then from Lemma~\ref{lemma305} we have
\begin{align*}
&\tau_j(u,\omega,v,s,u,\omega,v,a,b)
-\sum_{h}\tau_h(u,\omega,v,s)\tau_{j-h}(u,\omega,v,a,b)\\
=&\rho_j(u,\omega,v,s,u,\omega,v,a,b)+\rho_{j-1}(\omega,v,s,u,\omega,v,a)\\
&\ \ -\sum_{h}\big(\rho_h(u,\omega,v,s)+\rho_{h-1}(\omega,v)\big)
\big(\rho_{j-h}(u,\omega,v,a,b)+\rho_{j-h-1}(\omega,v,a)\big)\\
=&\sum_h \big(\rho_h(u,\omega,v,s)\rho_{j-h}(u,\omega,v,a,b)+\rho_h(u,\omega,v)\rho_{j-1-h}(\omega,v,a,b)\big)\\
&\ \ +\sum_h\big(\rho_{h}(\omega,v,s)\rho_{j-1-h}(u,\omega,v,a)+\rho_{h-1}(\omega,v)\rho_{j-1-h}(\omega,v,a)\big)\\
&\ \ -\sum_{h}\big(\rho_h(u,\omega,v,s)+\rho_{h-1}(\omega,v)\big)
\big(\rho_{j-h}(u,\omega,v,a,b)+\rho_{j-1-h}(\omega,v,a)\big)\\
=&\sum_{h}
\Big(\rho_h(u,\omega,v)\rho_{j-1-h}(\omega,v,a,b)+\rho_h(\omega,v,s)\rho_{j-1-h}(u,\omega,v,a)\\
&\ \ +\rho_{h}(u,\omega,v,s)\rho_{j-1-h}(\omega,v,a)+\rho_{h-1}(\omega,v)\rho_{j-h}(u,\omega,v,a,b)
\Big)\\
=&\sum_{h}
\Big(\rho_h(u,\omega,v)\big(
ab\rho_{j-1-h}(\omega,v)+\rho_{j-2-h}(\omega,v)+b\rho_{j-2-h}(\omega)
\big)\\
&\ \ +\big(s\rho_h(\omega,v)+\rho_{h-1}(\omega)\big)
\big(a\rho_{j-1-h}(u,\omega,v)+\rho_{j-2-h}(u,\omega)\big)\\
&\ \ +\big(s\rho_{h}(u,\omega,v)+\rho_{h-1}(u,\omega)\big)
\big(a\rho_{j-1-h}(\omega,v)+\rho_{j-2-h}(\omega)\big)\\
&\ \ +\rho_{h-1}(\omega,v)\big(
ab\rho_{j-h}(u,\omega,v)+\rho_{j-1-h}(u,\omega,v)+b\rho_{j-1-h}(u,\omega)
\big)
\Big)\\
=&(a+b+s)\sum_h
\big(\rho_{h}(u,\omega,v)\rho_{j-2-h}(\omega)+\rho_{h}(\omega,v)\rho_{j-2-h}(u,\omega)
\big).
\end{align*}
Hence, with respect to $a+b+s=0$ we see that (\ref{203}) is valid for $r\geq 2$.
\end{proof}

\subsection{Proof of Conjecture 1 for Characteristic 2}

In this subsection, we first investigate a family of sequences constructed recursively according to the identities derived in the previous subsection.
Using these sequences, we then show that for any integer $n\geq 3$, the graph $\Lambda_{2n-4,2^m}$ admits a backtrackless circuit of length $2n$ whenever $m\geq 2$. Combined with the known lower bound on the girth of the graph, this completes the proof of the main result of the paper.

Assume $m\geq 2$. Let $a,b\in\mathbb F^*_{2^m}$ satisfy $s=a+b\neq 0$. Define $X_1(a,b)$ to be the empty sequence $\eta$, and set
\begin{gather}
X_{2n}(a,b)=(X_n(a,b),s,X_n(a,b)),\\ X_{2n+1}(a,b)=(X_n(a,b),a,b,X_n(a,b)),
\\
Y_{n}(a,b)=(X_n(a,b),s),\ Z_n(a,b)=(X_n(a,b),a,b),
\end{gather}
for all $n\geq 1$.
Clearly, $X_n(a,b)$, $Y_n(a,b)$ and $Z_n(a,b)$ are sequences over $\mathbb{F}^*_{2^m}$ with lengths $n-1$, $n$ and $n+1$, respectively.

\begin{lemma}\label{lem3}
For $n\geq 2$ and $a,b\in\mathbb F^*_{2^m}$ with $s=a+b\neq 0$, we have
\begin{gather}
\tau_j(Y_n(a,b))=
\tau_j(Z_n(a,b))=0,\ \ \text{if }j\neq 0.
\label{205}
\end{gather}
\end{lemma}
\begin{proof}
In the proof of this lemma, the notations $X_n(a,b)$, $Y_n(a,b)$, $Z_n(a,b)$ are shortened as $X_n,Y_n,Z_n$, respectively, for convenience.
From
\begin{gather*}
Y_2=(s,s),\ Z_2=(s,a,b),\ Y_3=(a,b,s),\ Z_3=(a,b,a,b)
\end{gather*}
we see
\begin{gather*}
\tau_j(Y_2)=\left\{
\begin{array}{ll}
s^2,&\text{if }j=0,\\
0,&\text{if }j\neq 0,
\end{array}\right.
\tau_j(Z_2)=\left\{
\begin{array}{ll}
sab,&\text{if }j=0,\\
s+b+a,&\text{if }j=1,\\
0,&\text{if }j\not\in\{0,1\},
\end{array}\right.\\
Y_3=\sigma_1(Z_2),\ \
\tau_j(Z_3)=\left\{
\begin{array}{ll}
a^2b^2,&\text{if }j=0,\\
0,&\text{if }j\neq 0.
\end{array}\right.
\end{gather*}
Hence, from $s=a+b$ and Lemma~\ref{lemma010} we see that (\ref{205}) is valid for $n=2,3$.

Now we assume $k\geq 2$ and that (\ref{205}) is valid for $n=2,3,\ldots,2k-1$.
From (\ref{r01}) and
\begin{gather*}
Y_{2k}=(X_k,s,X_k,s)=(Y_k,Y_k),\\
Z_{2k+1}=(X_k,a,b,X_k,a,b)=(Z_k,Z_k)
\end{gather*}
we see $\tau_j(Y_{2k})=\tau_j(Z_{2k+1})=0$ if $j\neq 0$.
From (\ref{203}), $s=a+b$ and
\begin{gather*}
Z_{2k}=(X_k,s,X_k,a,b),\\
(X_k,s)=Y_k,\ (X_k,a,b)=Z_k,
\end{gather*}
we see $\tau_j(Z_{2k})=0$ if $j\neq 0$. Moreover, according to Lemma~\ref{lemma010} and
\begin{align*}
Y_{2k+1}=(X_k,a,b,X_k,s)=\sigma_{k}(Z_{2k}),
\end{align*}
we see $\tau_j(Y_{2k+1})=0$ if $j\neq 0$.
Hence, (\ref{205}) is valid for $n=2k,2k+1$.
Therefore, this lemma is true by induction.
\end{proof}

\begin{lemma}\label{lemma405}
For $n\geq3$ and $a,b\in\mathbb F^*_{2^m}$ with $s=a+b\neq 0$, let $\varpi=Y_{2n}(a,b)$. Then, we have
\begin{gather}
\Delta_j^{\varpi}=\nabla_j^{\varpi}=0,\ \ \ 1\leq j\leq n-1.
\label{212}
\end{gather}
\end{lemma}
\begin{proof}
Assume $X_n(a,b)=(u,\omega)$, where $u\in\mathbb{F}^*_{2^m}$ and $\omega\in(\mathbb{F}_{2^m}^*)^{n-1}$. Then, we have
\begin{gather*}
Y_n(a,b)=(u,\omega,s),\\
\varpi=(Y_n(a,b),Y_n(a,b))=(u,\omega,s,u,\omega,s).
\end{gather*}

From (\ref{300}) and (\ref{205}) we have
\begin{align*}
\nabla_{2t-1}^{\varpi}
=&\rho_{n-t}(u,\omega,s,u,\omega)\\
=&\sum_h \big(\rho_h(u,\omega,s)\rho_{n-t-h}(u,\omega)+
\rho_h(u,\omega)\rho_{n-t-1-h}(\omega)
\big)\\
=&\sum_{h}
\big(\rho_h(u,\omega,s)+\rho_{h-1}(\omega)\big)
\rho_{n-t-h}(u,\omega)\\
=&\sum_{h}
\tau_h(Y_n(a,b))
\rho_{n-t-h}(u,\omega)\\
=&\tau_0(Y_n(a,b))
\rho_{n-t}(u,\omega),\\
\Delta_{2t-1}^{\varpi}
=&\rho_{n-t}(\omega,s,u,\omega,s)\\
=&\sum_h \big(\rho_h(\omega,s)\rho_{n-t-h}(u,\omega,s)+
\rho_h(\omega)\rho_{n-t-1-h}(\omega,s)
\big)\\
=&\sum_{h}
\big(\rho_h(u,\omega,s)+\rho_{h-1}(\omega)\big)
\rho_{n-t-h}(\omega,s)\\
=&\sum_{h}
\tau_h(Y_n(a,b))
\rho_{n-t-h}(\omega,s)\\
=&\tau_0(Y_n(a,b))
\rho_{n-t}(\omega,s).
\end{align*}
Hence, we have
$\nabla_{2t-1}^{\varpi}=\Delta_{2t-1}^{\varpi}=0$ if $1\leq t\leq n/2$.

From (\ref{300}), (\ref{r10}) and (\ref{205}) we have
\begin{align*}
\nabla_{2t}^{\varpi}
=&\rho_{n-t}(u,\omega,s,u,\omega,s)\\
=&\sum_h\big(\rho_{h}(u,\omega,s)\rho_{n-t-h}(u,\omega,s)
+\rho_{h}(u,\omega)\rho_{n-t-1-h}(\omega,s)\big)\\
=&\sum_h\big(\rho_{h}(u,\omega,s)\rho_{n-t-h}(u,\omega,s)
+\rho_{h}(u,\omega,s)\rho_{n-t-1-h}(\omega)\big)\\
=&\sum_h\big(\rho_{h}(u,\omega,s)+\rho_{h-1}(\omega)\big)\rho_{n-t-h}(u,\omega,s)\\
=&\sum_h\tau_h(Y_n(a,b))\rho_{n-t-h}(u,\omega,s)\\
=&\tau_0(Y_n(a,b))\rho_{n-t}(u,\omega,s),
\end{align*}
which equals 0 if $1\leq t< n/2$. Moreover, from (\ref{205}) and
\begin{align*}
\Delta_{2t}^{\varpi}
=&\rho_{n-1-t}(\omega,s,u,\omega)\\
=&\rho_{n-t}(u,\omega,s,u,\omega,s)+\tau_{n-t}(u,\omega,s,u,\omega,s)\\
=&\nabla_{2t}^{\varpi}+\tau_{n-t}(Y_{2n}(a,b)),
\end{align*}
we see $\Delta_{2t}^{\varpi}=0$ if $1\leq t< n/2$.

Hence, \eqref{212} holds.
\end{proof}

Now we can deduce the following theorem which confirms Conjecture 1 for the case of characteristic 2.

\begin{theorem}\label{thm-1}
For $m\geq 2$ and $n\geq 3$,
\begin{gather}g(\Lambda_{2n-4,2^m})=g(\Lambda_{2n-5,2^m})=2n.
\label{408}
\end{gather}
\end{theorem}
\begin{proof}
For $a,b\in\mathbb F^*_{2^m}$ with $s=a+b\neq 0$, let $\varpi=Y_{2n}(a,b)=(c_1,c_2,\ldots,c_{2n})$ and
\begin{gather*}
\gamma_{2n-4}(\varpi)=[l^{(1)}]\langle r^{(1)}\rangle\cdots[l^{(n)}]\langle r^{(n)}\rangle
[l^{(n+1)}]\langle r^{(n+1)}\rangle.
\end{gather*}

From Lemmas \ref{lemma306} and \ref{lemma405} one can check easily $$[l^{(n+1)}]=(0,0,\ldots,0)=[0]=[l^{(1)}].$$
Moreover, since the first entry of
$\langle r^{(n+1)}\rangle$ is
$$
c_2+c_4+\cdots+c_{2n}=\Delta^{\varpi}_1=0,
$$
from $[l^{(n+1)}]\sim\langle r^{(n+1)}\rangle$ and $[l^{(n+1)}]=[0]$
we see $\langle r^{(n+1)}\rangle=\langle 0\rangle=\langle r^{(1)}\rangle$.
Hence, $$[l^{(1)}]\langle r^{(1)}\rangle\cdots[l^{(n)}]\langle r^{(n)}\rangle$$ is a backtrackless circuit of $\Lambda_{2n-4,2^m}$ and thus we have
$$g(\Lambda_{2n-5,2^m})\leq g(\Lambda_{2n-4,2^m})\leq 2n.$$
Therefore, with respect to (\ref{000}) we see (\ref{408}).
\end{proof}

\section{Concluding Remarks}

This paper deals with the girth conjecture for Lazebnik-Ustimenko bipartite graphs $D(k,q)$. Adopting the standard analytical framework established in \cite{Cheng14,Cheng16,XCT2023,XCT23}, we confirm the conjecture for characteristic 2. Subsequently, $p=2$ is the first characteristic for which the girth of $D(k,q)$ is determined completely for all integers $k\geq 2$.
\renewcommand\refname{Reference}

\end{document}